\documentclass[preprint,12pt]{elsarticle}

\usepackage{amsmath,amssymb,amsthm,mathtools}
\usepackage{graphicx}
\usepackage{tikz}
\usetikzlibrary{positioning}
\usepackage{subcaption}
\usepackage{placeins}
\usepackage{enumitem,xcolor,microtype}
\usepackage{needspace}
\usepackage[margin=2.5cm]{geometry}
\usepackage[colorlinks=true,linkcolor=blue!55!black,urlcolor=blue!55!black]{hyperref}
\usepackage{xurl}
\usepackage[nameinlink,capitalise,noabbrev]{cleveref}

\allowdisplaybreaks

\newtheoremstyle{plaincites}{\topsep}{\topsep}{\itshape}{}%
  {\bfseries}{.}{5pt plus 1pt minus 1pt}%
  {\thmname{#1}\thmnumber{ #2}\thmnote{ {\normalfont#3}}}
\theoremstyle{plaincites}
\newtheorem{theorem}{Theorem}[section]
\newtheorem{lemma}[theorem]{Lemma}
\newtheorem{proposition}[theorem]{Proposition}

\theoremstyle{definition}
\newtheorem{definition}[theorem]{Definition}
\theoremstyle{remark}

\numberwithin{equation}{section}

\newcommand{\one}{\boldsymbol 1}
\newcommand{\T}{\mathsf T}
\newcommand{\gjoin}{\mathbin{\vee}}

\begin{document}

\begin{frontmatter}

\title{Characterization of graphs with second largest eigenvalue at most 1
and clique number at least 90}

\author{Chaohui Chen}
\ead{cch956833210@163.com}
\author{Hangxi Cha}
\ead{2433949@tongji.edu.cn}
\author{Haiying Shan\corref{cor1}}
\ead{shan_haiying@tongji.edu.cn}
\affiliation{organization={
School of Mathematical Sciences, Key Laboratory of Intelligent Computing and Applications\\
(Ministry of Education), Tongji University},
            city={Shanghai},
            postcode={200092},
            country={P.R. China}}
\cortext[cor1]{Corresponding author.}
\nonumnote{This work was supported by the National Natural Science Foundation of China (No.~12271182).}
\begin{abstract}
The problem of characterizing graphs whose second largest adjacency
eigenvalue does not exceed $1$ was posed by A.~J. Hoffman and remains
open in general. We resolve it for graphs with clique number at least
$90$. Let $\lambda_2(G)$ be the second largest eigenvalue of the adjacency
matrix $A(G)$ of a graph $G$, and let $\overline G$ denote the complement of $G$.
Let $\boldsymbol{b}_G\in\{0,1\}^{V(G)}$ indicate the
vertices belonging to a clique of size at least four in $G$. For every
graph $G$ with $\omega(G)\ge90$, we prove that $\lambda_2(G)\le1$ if
and only if $I-A(G)+\boldsymbol{b}_G\boldsymbol{b}_G^{\T}\succeq0$.
Equivalently, $\lambda_2(G)\le1$ if and only if the marked graph
$(\overline G,\boldsymbol{b}_G)$ is a marked union of irreducible marked graphs,
each of which is an induced marked subgraph of an extended generalized line
graph, $(2K_1,\boldsymbol0)$, or an exceptional graph with all vertices marked.
The clique
number bound is sharp: we construct a graph $G^*$ with clique number
$89$ and $\lambda_2(G^*)=1$ for which
$I-A(G^*)+\boldsymbol{b}_{G^*}\boldsymbol{b}_{G^*}^{\T}\not\succeq0$.
The proof combines a maximum clique reduction with an exact enumeration
of minimal forbidden marked graphs.
\end{abstract}


\end{frontmatter}

\section{Introduction}

Unless otherwise stated, all graphs are finite and simple. For a graph $G$ of order
$n$, let $V(G)$, $E(G)$, $A(G)$, and $N_G(v)$ denote its vertex set,
edge set, adjacency matrix, and the neighborhood of $v$, respectively.
For $S\subseteq V(G)$, write $G[S]$ for the subgraph induced by $S$,
and $\overline G$ for the complement of $G$.
The adjacency eigenvalues of $G$, counted with multiplicity, are denoted by
$\lambda_1(G)\ge\lambda_2(G)\ge\cdots\ge\lambda_n(G)$.
For a real symmetric matrix $M$, let $\lambda_{\min}(M)$ denote its
least eigenvalue, and write $M\succeq0$ when $M$ is positive semidefinite.
A clique in $G$ is a set of pairwise adjacent vertices, and the clique
number $\omega(G)$ is the maximum size of a clique in $G$.
Write $\alpha(G)$ for the independence number of $G$.

As usual, $K_n$, $P_n$, and $C_n$ denote the complete graph, path,
and cycle of order $n$, respectively, and $K_{n_1,\ldots,n_t}$ is the
complete $t$-partite graph with parts of the specified orders.
We write $G_1\cup G_2$ for the disjoint union, and $G_1\gjoin G_2$
for the join, obtained by adding all edges between $G_1$ and $G_2$.
For a matrix $M$ indexed by a vertex set, $M[S]$ denotes its principal
submatrix on $S$.\Needspace{4\baselineskip} We use bold letters for vectors and the
corresponding ordinary letters with subscripts for their
entries. For a vector $\boldsymbol{x}$, $x_v$ denotes its entry
indexed by $v$, and $\boldsymbol{x}_S$ denotes its subvector indexed
by $S$. The symbol $\oplus$ denotes the direct sum of matrices.
We use $I$ and $J$ for identity and all-ones matrices, and
$\boldsymbol0$ and $\one$ for all-zeros and all-ones vectors, with
subscripts indicating sizes or index sets when needed.

For a connected regular graph, the gap between its largest and
second largest adjacency eigenvalues is related to connectivity,
expansion, and pseudorandomness \cite{BrouwerHaemers2012}.
From a structural viewpoint, one may also ask which graphs have their
second largest eigenvalue bounded by a fixed small constant.
The problem of characterizing graphs whose second largest adjacency
eigenvalue does not exceed $1$ was posed by A.~J. Hoffman and first
studied by Cvetkovi\'c in 1982 \cite{Cvetkovic1982}. The restriction
$\lambda_2(G)\le1$ is inherited by induced subgraphs of order at least
two, by eigenvalue interlacing, making forbidden induced subgraphs a
natural tool for its study. Cvetkovi\'c also pointed out a connection
with complements of graphs whose least eigenvalue is at least $-2$.
This links the problem to the extensive theory of graphs with smallest
eigenvalue at least $-2$, including the classification of Cameron,
Goethals, Seidel and Shult \cite{CGSS1976}; see also \cite{CRS2004}.

Several classes of graphs with $\lambda_2\le1$ have since been
characterized. Petrovi\'c determined the connected bipartite graphs
\cite{Petrovic1991}, and Petrovi\'c and Mileki\'c treated line graphs
and generalized line graphs \cite{PetrovicMilekic1998,PetrovicMilekic2000}.
Stani\'c used the star complement technique to study graphs with
$\lambda_2=1$, identifying star complements among trees and complete
graphs and investigating their maximal extensions \cite{Stanic2007}.
He also characterized regular graphs and coronas other than cones with
$\lambda_2\le1$ \cite{Stanic2010}.
More recently, Liu, Chen and Stani\'c determined all connected
$\{K_{1,3},K_5-e\}$-free graphs with this spectral property
\cite{LiuChenStanic2021}, and subsequently all connected diamond-free (i.e., $(K_4-e)$-free)
graphs \cite{LiuChenStanic2024}. Chen, Shan, Liu and Stani\'c extended
the former result to all connected claw-free graphs
\cite{ChenShanLiuStanic2026}. Further results for regular graphs were
obtained by Wang and Zhu \cite{WangZhu2026}.

Another line of work concerns graphs subject to topological
restrictions. Li and Sun characterized connected outerplanar graphs
with $\lambda_2\le1$ \cite{LiSun2023}. Cheng and Li subsequently
determined the connected triangle-free planar graphs with the same
property \cite{ChengLi2025}, while Cheng extended the outerplanar
result to connected $K_4$-minor-free graphs \cite{Cheng2026}.
Very recently, Geng et al. announced a characterization of all
connected planar graphs satisfying $\lambda_2\le1$
\cite{GengEtAl2026}. Despite these developments, the characterization
of unrestricted graphs with $\lambda_2\le1$ remains open.

A different approach is to impose a lower bound on the clique number.
Liu, Chen, Stani\'c and Shan characterized the graphs with clique number at
least $54$ and $\lambda_2\le(\sqrt5-1)/2$ \cite{LiuChenStanicShan2025}.
For graphs with $\lambda_2\le1$, the connection with graphs of least eigenvalue
at least $-2$ suggests using the marked graph extension of the
Cameron--Goethals--Seidel--Shult theory
\cite{ChenLiuShanStanicSubmitted}. We use the following formulation.

\begin{definition}
A \emph{marked graph} is a pair \((G,\boldsymbol{b})\), where
\(\boldsymbol{b}\in\{0,1\}^{V(G)}\) is a $0$--$1$ vector.
A vertex \(v\) is \emph{marked} if \(b_v=1\), and
\emph{unmarked} otherwise. Its \emph{marked adjacency matrix} is
\[
 \widehat A(G,\boldsymbol{b})=A(G)+\boldsymbol{b}\boldsymbol{b}^{\T}-J.
\]
In particular,
\(\widehat A(\overline G,\boldsymbol{b})+2I
=I-A(G)+\boldsymbol{b}\boldsymbol{b}^{\T}\).
\end{definition}

For a graph $G$, define its \emph{canonical marking}
$\boldsymbol{b}_G\in\{0,1\}^{V(G)}$ with entries
\[
 (\boldsymbol{b}_G)_v:=
 \begin{cases}
 1,&\text{if $v$ belongs to a $K_4$ in $G$,}\\
 0,&\text{otherwise}.
 \end{cases}
\]

Our main result is the following.

\begin{theorem}\label{thm:main}
Let $G$ be a graph with $\omega(G)\ge90$.
Then $\lambda_2(G)\le1$ if and only if
\[
 \widehat A(\overline G,\boldsymbol{b}_G)+2I\succeq0.
\]
\end{theorem}

The reverse implication follows from Proposition~6.3 of \cite{ChenLiuShanStanicSubmitted}.
The forward implication is proved by a maximum clique reduction and
a finite list of minimal forbidden marked graphs. The bound $90$ cannot
be lowered, as shown by the example in Section~4.

A structural characterization of marked graphs whose marked adjacency
matrices have least eigenvalue at least $-2$ was obtained in
\cite{ChenLiuShanStanicSubmitted}. The relevant definitions and result
are recalled in Section~5. Combining that classification with
Theorem~\ref{thm:main} gives the following structural consequence of
our main result.

\begin{theorem}\label{thm:large-clique-structure}
Let $G$ be a graph with $\omega(G)\ge90$.
Then $\lambda_2(G)\le1$ if and only if $(\overline G,\boldsymbol{b}_G)$ is a
marked union of irreducible marked graphs, each of which is one of
the following:
\begin{enumerate}
\item[(i)] an induced marked subgraph of an extended generalized line graph;
\item[(ii)] $(2K_1,\boldsymbol0)$;
\item[(iii)] an exceptional graph with all vertices marked.
\end{enumerate}
\end{theorem}

The rest of the paper is organized as follows. Section~2 collects
preliminary matrix results and studies minimal forbidden marked
graphs and their finite enumeration.
Section~3 proves Theorem~\ref{thm:main} using a maximum clique
reduction and finite verification. Section~4 shows that the
clique number bound is sharp, and Section~5 recalls a structural
characterization of marked graphs and proves
Theorem~\ref{thm:large-clique-structure}.

\section{Preliminaries and finite enumeration}

We first recall the eigenvalue interlacing theorem, Weyl's inequality, and the Schur complement criterion.

\begin{lemma}[{\cite[Corollary~2.5.2]{BrouwerHaemers2012}}]\label{lem:interlacing}
Let $M$ be a real symmetric matrix of order $n$ with eigenvalues
$\mu_1\ge\cdots\ge\mu_n$, and let $B$ be a principal submatrix of
$M$ of order $m$ with eigenvalues $\nu_1\ge\cdots\ge\nu_m$.
Then
\[
 \mu_i\ge\nu_i\ge\mu_{i+n-m}\qquad(1\le i\le m).
\]
\end{lemma}

\begin{lemma}[{\cite[Theorem~2.8.1]{BrouwerHaemers2012}}]\label{lem:weyl}
Let $M$ and $N$ be real symmetric matrices of order $n$,
with eigenvalues arranged in nonincreasing order. Then
\[
\lambda_i(M+N)\ge
\lambda_j(M)+\lambda_{n+i-j}(N)
\qquad(1\le i\le j\le n).
\]
\end{lemma}

For a real symmetric matrix $M$, let $n_-(M)$ denote the number of its
negative eigenvalues, counted with multiplicity. In particular,
$M\succeq0$ if and only if $n_-(M)=0$.

\Needspace{6\baselineskip}
\begin{lemma}[\cite{Haynsworth1968}]\label{lem:schur-inertia}
Let
$M=\begin{pmatrix}B&E^{\T}\\ E&C\end{pmatrix}$
be a real symmetric matrix with nonsingular $B$, and let
$D=C-EB^{-1}E^{\T}$ be the Schur complement of $B$ in $M$.
Then
\[
 \det M=\det B\det D,\qquad n_-(M)=n_-(B)+n_-(D).
\]
\end{lemma}

For a marked graph $(H,\boldsymbol{b})$ and $S\subseteq V(H)$, its
\emph{induced marked subgraph} on $S$ is $(H[S],\boldsymbol{b}_S)$.
An isomorphism of marked graphs preserves adjacency and the marking.
A marked graph $(H,\boldsymbol{b})$ is a \emph{minimal forbidden marked graph}
if $\widehat A(H,\boldsymbol{b})+2I\not\succeq0$, but
$\widehat A(H,\boldsymbol{b})[S]+2I\succeq0$ for every proper subset
$S\subsetneq V(H)$.
For a real symmetric matrix $M$, its \emph{support graph} is the simple
graph on the index set of $M$ in which distinct vertices $u,v$ are
adjacent if $M_{uv}\ne0$.

\begin{lemma}\label{lem:minimal-indefinite}
Let $M$ be a real symmetric matrix.
If $M\not\succeq0$ and every proper principal submatrix of $M$
is positive semidefinite, then $M$ is nonsingular,
$n_-(M)=1$, and the support graph of $M$ is connected.
\end{lemma}

\begin{proof}
By Lemma~\ref{lem:interlacing}, $n_-(M)\le1$. Since $M\not\succeq0$,
we have $n_-(M)=1$. All its proper principal minors are
nonnegative.  If \(\det M\ge0\), all principal minors would be
nonnegative, implying \(M\succeq0\).  Thus \(\det M<0\).  Finally, if the support graph of $M$ were disconnected,
a proper diagonal block would already fail to be positive semidefinite.
\end{proof}

\begin{lemma}[{\cite{KYY2018}}]\label{lem:KYY-bound}
Let \(M\) be a real symmetric matrix whose diagonal entries belong to
\(\{0,-1\}\) and whose off-diagonal entries are integers.  If
\(\lambda_{\min}(M)<-2\), then some principal submatrix of \(M\)
of order at most ten has a smallest eigenvalue less than \(-2\).
\end{lemma}

\begin{theorem}\label{thm:ten-bound}
Let $(H,\boldsymbol{b})$ be a minimal forbidden marked graph. Then the
support graph of $\widehat A(H,\boldsymbol{b})+2I$ is connected, and $|V(H)|\le10$.
\end{theorem}

\begin{proof}
By Lemma~\ref{lem:minimal-indefinite}, the support graph of
$\widehat A(H,\boldsymbol{b})+2I$ is connected. Apply
Lemma~\ref{lem:KYY-bound} to $M=\widehat A(H,\boldsymbol{b})$.
Its diagonal entries are $b_v-1\in\{0,-1\}$ for $v\in V(H)$,
and its off-diagonal entries are integers. Since $\lambda_{\min}(M)<-2$, there is
$S\subseteq V(H)$ with $|S|\le10$ such that
$\widehat A(H,\boldsymbol{b})[S]+2I\not\succeq0$.
By the minimality of $(H,\boldsymbol{b})$, we have $S=V(H)$, and hence
$|V(H)|\le10$.
\end{proof}

Let \(\mathcal D\) be a complete set of representatives of the minimal
forbidden marked graphs up to marked graph isomorphism, and let
$H^*:=K_1\gjoin(K_6\cup K_2\cup K_1)$.

\begin{proposition}\label{prop:D-enumeration}
The family \(\mathcal D\) contains \(1878\) marked graphs.
Moreover, the marked graph \((H^*,\one)\) belongs to \(\mathcal D\).
\end{proposition}

\begin{proof}
By Theorem~\ref{thm:ten-bound}, for every
$(H,\boldsymbol{b})\in\mathcal D$, the support graph of
$\widehat A(H,\boldsymbol{b})+2I$ is connected and
$|V(H)|\le10$. One could obtain $\mathcal D$ by enumerating all graphs
of order at most ten with all possible markings. For computational
efficiency, we instead use recursive vertex extension.

For a marked graph $(H,\boldsymbol{b})$, let
$M(H,\boldsymbol{b})=\widehat A(H,\boldsymbol{b})+2I$ and let $\Gamma$ be its support graph.
The marking and $\Gamma$ determine $H$: for distinct vertices $u,v$,
\[
 uv\in E(H)\quad\text{if and only if}\quad
 \begin{cases}
 uv\in E(\Gamma),&b_u=b_v=1,\\
 uv\notin E(\Gamma),&\text{otherwise}.
 \end{cases}
\]
We start with a single vertex, either marked or unmarked.
For each marked graph $(H,\boldsymbol{b})$ of order $n\le9$ with connected
support and $M(H,\boldsymbol{b})\succeq0$, we generate all marked graphs
$(H',\boldsymbol{b}')$ obtained by adding a new vertex with either marking
and any nonempty neighborhood in the support graph.
If $M(H',\boldsymbol{b}')\succeq0$ and $|V(H')|\le9$, we retain
$(H',\boldsymbol{b}')$ for further extension. If
$M(H',\boldsymbol{b}')\not\succeq0$, we record $(H',\boldsymbol{b}')$
precisely when every single vertex deletion leaves a positive
semidefinite principal submatrix. This is equivalent to requiring every
proper principal submatrix to be positive semidefinite. At each order,
duplicates are removed up to marking-preserving isomorphism.

To see that the enumeration is exhaustive, observe that every connected
support graph of order at least two has a vertex whose deletion leaves
it connected: take a leaf of a spanning tree. Deleting such a vertex
from a marked graph with connected support and positive semidefinite
matrix gives a marked graph of order one less whose support is connected
and whose matrix is positive semidefinite. Induction therefore shows
that every such marked graph of order at most nine is generated.
The same deletion applied to a minimal forbidden marked graph gives a
marked graph with these properties, since its order is at most ten and
every proper principal submatrix is positive semidefinite. Thus every
member of $\mathcal D$ is generated.

The enumeration uses exact integer arithmetic (see \hyperref[sec:data-availability]{Data availability})
and gives the following counts by order
\[
 \begin{array}{c|rrrrrrrrrr}
 n&1&2&3&4&5&6&7&8&9&10\\ \hline
 \text{classes}&0&0&4&9&14&18&22&75&323&1413
 \end{array}
\]
Thus $|\mathcal D|=1878$. Among these $1878$ marked graphs,
$1812$ are all marked and correspond to the classical minimal forbidden
induced subgraphs for graphs with least eigenvalue at least $-2$
enumerated by Bussemaker and Neumaier \cite{BussemakerNeumaier1992}.
The remaining $66$ have at least one unmarked vertex.

To verify that $(H^*,\one)\in\mathcal D$, we compute
\[
 \det(2I+A(H^*))=-1
\]
and verify that $2I+A(H^*-v)\succeq0$ for every $v\in V(H^*)$
(see \hyperref[sec:data-availability]{Data availability}).
Therefore $(H^*,\one)\in\mathcal D$.
\end{proof}

\begin{proposition}\label{prop:finite-screen}
The only member $(H,\boldsymbol{b})$ of $\mathcal D$ satisfying
\[
 2\boldsymbol{b}^{\T}\bigl(\widehat A(H,\boldsymbol{b})+2I\bigr)^{-1}\boldsymbol{b}\le-67
\]
is $(H^*,\one)$, up to marked graph isomorphism.
\end{proposition}

\begin{proof}
By Lemma~\ref{lem:minimal-indefinite}, $\widehat A(H,\boldsymbol{b})+2I$
is nonsingular for every $(H,\boldsymbol{b})\in\mathcal D$.
For each of the $1878$ marked graphs in $\mathcal D$, we solve
\[
 \bigl(\widehat A(H,\boldsymbol{b})+2I\bigr)\boldsymbol{x}=\boldsymbol{b}
\]
in exact rational arithmetic and check whether
$2\boldsymbol{b}^{\T}\boldsymbol{x}\le-67$.
Only $(H^*,\one)$, entry~$792$ in the catalogue, satisfies this inequality
(see \hyperref[sec:data-availability]{Data availability}).
\end{proof}

\begin{lemma}\label{lem:clique-forced}
Let $G$ be a graph with $\omega(G)\ge7$, and let
$\boldsymbol{b}\in\{0,1\}^{V(G)}$ satisfy
$\widehat A(\overline G,\boldsymbol{b})+2I\succeq0$.
Then $\boldsymbol{b}=\boldsymbol{b}_G$. In particular, such a vector $\boldsymbol{b}$ is unique.
\end{lemma}

\begin{proof}
By the definition of $\boldsymbol{b}_G$, it suffices to show that
$b_v=1$ if and only if $v$ belongs to a $K_4$ in $G$, for every
$v\in V(G)$.
Let $M=\widehat A(\overline G,\boldsymbol{b})+2I$.
First, let $K'$ be a clique of size four in $G$. Then $M[K']\succeq0$.
Suppose that $b_v=0$ for some $v\in K'$, and let $S=K'\setminus\{v\}$.
In the vertex order $\{v\},S$, we have
\[
 M[K']=
 \begin{pmatrix}
  1&-\one_3^{\T}\\
  -\one_3&2I_3-J_3+\boldsymbol{b}_S\boldsymbol{b}_S^{\T}
 \end{pmatrix},
\]
where $\boldsymbol{b}_S$ is the restriction of $\boldsymbol{b}$ to $S$.
Since $M[K']\succeq0$, Lemma~\ref{lem:schur-inertia} gives
$2I_3-2J_3+\boldsymbol{b}_S\boldsymbol{b}_S^{\T}\succeq0$.
However,
\[
 \one_3^{\T}(2I_3-2J_3+\boldsymbol{b}_S\boldsymbol{b}_S^{\T})\one_3
 =6-18+(\one_3^{\T}\boldsymbol{b}_S)^2\le6-18+9=-3<0,
\]
a contradiction. Hence $b_v=1$ for every vertex $v$ belonging to a $K_4$ in $G$.

Conversely, let $v\in V(G)$ satisfy $b_v=1$, and let $K$ be a clique
of size $k\ge7$ in $G$. If $v\in K$, then $v$ belongs to a $K_4$.
Suppose that $v\notin K$. By the preceding argument, $b_u=1$ for every
$u\in K$. Let $r=|K\setminus N_G(v)|$.
Let $\boldsymbol{h}\in\{0,1\}^{K}$ be defined by
$h_u=1-A(G)_{uv}$ for $u\in K$, so that
$\boldsymbol{h}^{\T}\boldsymbol{h}=r$.
In the vertex order $K,\{v\}$, we have
\[
 M[K\cup\{v\}]=
 \begin{pmatrix}
  2I_k&\boldsymbol{h}\\
  \boldsymbol{h}^{\T}&2
 \end{pmatrix}.
\]
Since $M[K\cup\{v\}]\succeq0$ and $2I_k\succ0$,
Lemma~\ref{lem:schur-inertia} gives
\[
 0\le2-\boldsymbol{h}^{\T}(2I_k)^{-1}\boldsymbol{h}
 =2-\frac r2.
\]
Thus $r\le4$, so $v$ has at least $k-4\ge3$ neighbors in $K$
and belongs to a $K_4$. Hence $\boldsymbol{b}=\boldsymbol{b}_G$.
\end{proof}

\begin{proposition}\label{prop:clique-schur}
Let $G$ be a graph with $\lambda_2(G)\le1$ and $\omega(G)\ge12$,
and let $K$ be a maximum clique of size $k=\omega(G)$.
Then for every $v\in V(G)\setminus K$,
\[
 |N_G(v)\cap K|\in\{0,1,2,k-4,k-3,k-2,k-1\}.
\]
\end{proposition}

\begin{proof}
Let $v\in V(G)\setminus K$ and $a=|N_G(v)\cap K|$.
Let $\boldsymbol{h}\in\{0,1\}^{K}$ be defined by
$h_u=A(G)_{uv}$ for $u\in K$.
In the vertex order $K,\{v\}$, we have
\[
 I-A(G[K\cup\{v\}])=
 \begin{pmatrix}
  2I_k-J_k&-\boldsymbol{h}\\
  -\boldsymbol{h}^{\T}&1
 \end{pmatrix}.
\]
We have
\[
 (2I_k-J_k)^{-1}=\frac12I_k-\frac1{2(k-2)}J_k.
\]
By Lemma~\ref{lem:interlacing} and $\lambda_2(G)\le1$,
\[
 n_-\bigl(I-A(G[K\cup\{v\}])\bigr)\le1=n_-(2I_k-J_k).
\]
By Lemma~\ref{lem:schur-inertia}, the Schur complement of $2I_k-J_k$
is nonnegative. As
$\boldsymbol{h}^{\T}\boldsymbol{h}=\one_k^{\T}\boldsymbol{h}=a$,
we obtain
\[
 0\le 1-\boldsymbol{h}^{\T}(2I_k-J_k)^{-1}\boldsymbol{h}
 =1-\frac a2+\frac{a^2}{2(k-2)}=:f(a).
\]
Since $f$ is convex and
$f(3)=f(k-5)=\frac{11-k}{2(k-2)}<0$,
we have $f(a)<0$ whenever $3\le a\le k-5$.
Hence $a\notin\{3,\ldots,k-5\}$. Moreover, $a\ne k$
because $K$ is maximum. This proves the proposition.
\end{proof}

\section{Proof of Theorem~\ref{thm:main}}

To prove the forward implication, assume $\lambda_2(G)\le1$
and $\omega(G)\ge90$.
Fix a maximum clique $K$ of size $k=\omega(G)$,
and let $U=V(G)\setminus K$.
By Proposition~\ref{prop:clique-schur}, for every $v\in U$,
either $|N_G(v)\cap K|\le2$ or $|N_G(v)\cap K|\ge k-4$.
Define $\boldsymbol{b}\in\{0,1\}^{V(G)}$ by
\[
 b_v=\begin{cases}
 1,&v\in K,\\
 0,&v\in U,\ |N_G(v)\cap K|\le2,\\
 1,&v\in U,\ |N_G(v)\cap K|\ge k-4.
 \end{cases}
\]
For the rest of this section, write
$\widehat A=\widehat A(\overline G,\boldsymbol{b})$.
For $v\in U$, define $K(v)\subseteq K$ by
\[
 K(v)=
 \begin{cases}
 N_G(v)\cap K,&b_v=0,\\
 K\setminus N_G(v),&b_v=1.
 \end{cases}
\]
Thus $|K(v)|\le2$ if $b_v=0$, and
$1\le|K(v)|\le4$ if $b_v=1$, since $K$ is maximum.

In the vertex order $K,U$, the matrix $\widehat A+2I$ has the form
\[
 \begin{pmatrix}
  2I_k&P^{\T}\\
  P&\widehat A[U]+2I
 \end{pmatrix},
\]
where $P$ is the $U\times K$ block. For $u\in U$ and $v\in K$,
$P_{uv}=b_u-A(G)_{uv}$, which equals $2b_u-1$ if $v\in K(u)$
and $0$ otherwise. Define
$T=2\bigl(\widehat A[U]+2I-\tfrac12PP^{\T}\bigr)$.
Thus, for every $u,v\in U$,
\begin{equation}
 T_{uv}=2\bigl(\delta_{uv}-A(G)_{uv}+b_ub_v\bigr)
 -(2b_u-1)(2b_v-1)|K(u)\cap K(v)|.
 \label{eq:Tcore}
\end{equation}
Here $\delta_{uv}$ is the Kronecker delta, equal to $1$ if $u=v$
and $0$ otherwise.
\begin{lemma}\label{lem:marked-schur}
For every $U'\subseteq U$, we have
$\widehat A[K\cup U']+2I\succeq0$ if and only if $T[U']\succeq0$.
\end{lemma}

\begin{proof}
Fix $U'\subseteq U$. In the vertex order $K,U'$, the matrix
$\widehat A[K\cup U']+2I$ has the form
\[
 \begin{pmatrix}
  2I_k&E^{\T}\\
  E&\widehat A[U']+2I
 \end{pmatrix},
\]
where $E=P[U',K]$. By the definition of $T$,
$T[U']=2\bigl(\widehat A[U']+2I-\tfrac12EE^{\T}\bigr)$.
Since $2I_k\succ0$, Lemma~\ref{lem:schur-inertia} gives
\[
 n_-\bigl(\widehat A[K\cup U']+2I\bigr)=n_-(T[U']).
\]
This proves the equivalence.
\end{proof}

We now prove that $\widehat A+2I\succeq0$ by contradiction.
Suppose that $\widehat A+2I\not\succeq0$.
By Lemma~\ref{lem:marked-schur}, $T[U]\not\succeq0$.
Choose $X\subseteq U$ of minimum cardinality such that
$T[X]\not\succeq0$. Thus $T[X']\succeq0$ for every
$X'\subseteq U$ with $|X'|<|X|$.
By Lemma~\ref{lem:marked-schur},
$\widehat A[K\cup X]+2I\not\succeq0$.
Hence there is $W\subseteq K\cup X$ such that
$(\overline G[W],\boldsymbol{b}_W)$ is a minimal forbidden marked graph.
By Theorem~\ref{thm:ten-bound}, $|W|\le10$.

We have $W\cap U=X$. Otherwise, since $W\subseteq K\cup X$,
we have $|W\cap U|<|X|$. As
$\widehat A[W]+2I\not\succeq0$ and
$W\subseteq K\cup(W\cap U)$,
Lemma~\ref{lem:marked-schur} gives
$T[W\cap U]\not\succeq0$, contradicting
the minimum cardinality of $X$.

Put $T_X=T[X]$, $K^{\circ}=\bigcup_{v\in X}K(v)$,
$K'=K\setminus K^{\circ}$, and $t=|K'|$.
In particular, $1\le|X|\le10$.

We use the following elementary bound.

\begin{lemma}\label{lem:set-union}
Let $S_1,\ldots,S_m$ be finite sets of size at most three, where $m\ge1$.
Suppose that for each $i=2,\ldots,m$ with $|S_i|=3$, there exists $j<i$ such that
$S_i\cap S_j\ne\varnothing$. Then
\[
 \left|\bigcup_{i=1}^m S_i\right|\le 2m+1.
\]
\end{lemma}

\begin{proof}
The first set contributes at most three elements, and each subsequent
set contributes at most two new elements. Hence the union has size
at most $3+2(m-1)=2m+1$.
\end{proof}

\begin{lemma}\label{lem:minimal-core}
$|K^{\circ}|\le21$ and hence $t\ge69$.
\end{lemma}

\begin{proof}
If $|X|\le2$, then $|K^{\circ}|\le4|X|\le8$.

Assume $|X|\ge3$. By Lemma~\ref{lem:minimal-indefinite},
$T_X$ is nonsingular and its support graph is connected.
By the minimality of $|X|$, we have $(T_X)_{vv}\ge0$ for every
$v\in X$. Suppose that $(T_X)_{vv}=0$ for some $v\in X$.
For any $u\in X\setminus\{v\}$, the matrix $T[\{u,v\}]$ is
positive semidefinite, so
\[
 0\le\det T[\{u,v\}]
 =(T_X)_{uu}(T_X)_{vv}-(T_X)_{uv}^2
 =-(T_X)_{uv}^2.
\]
This implies $(T_X)_{uv}=0$ for every $u\in X\setminus\{v\}$,
contradicting the nonsingularity of $T_X$. Thus $(T_X)_{vv}>0$
for all $v\in X$. Since \eqref{eq:Tcore} gives
$(T_X)_{vv}=2-|K(v)|$ if $b_v=0$ and
$(T_X)_{vv}=4-|K(v)|$ if $b_v=1$, we obtain
\begin{equation}
 |K(v)|\le
 \begin{cases}
 1,&b_v=0,\\
 3,&b_v=1,
 \end{cases}
 \qquad(v\in X).
 \label{eq:Kv-bound}
\end{equation}

Take a spanning tree of the support graph of $T_X$, rooted at an
arbitrary vertex, and order its vertices as $v_1,\ldots,v_{|X|}$ so that
each parent precedes its children. For each $2\le i\le|X|$ with
$|K(v_i)|=3$, let $v_j$ be the parent of $v_i$ in the tree.
Then $j<i$ and $(T_X)_{v_iv_j}\ne0$.
If $K(v_i)\cap K(v_j)=\varnothing$, then $b_{v_i}=1$ and
\[
 (T_X)_{v_iv_i}=1,\qquad
 (T_X)_{v_iv_j}=2(b_{v_j}-A(G)_{v_iv_j})\in\{-2,2\},\qquad
 (T_X)_{v_jv_j}\le3.
\]
The principal submatrix on $\{v_i,v_j\}$ would have determinant
at most $3-4<0$, contrary to its positive semidefiniteness.
Thus $K(v_i)\cap K(v_j)\ne\varnothing$ for every $2\le i\le|X|$
with $|K(v_i)|=3$. Applying Lemma~\ref{lem:set-union} to
$K(v_1),\ldots,K(v_{|X|})$, we obtain
\[
|K^{\circ}|=\left|\bigcup_{i=1}^{|X|}K(v_i)\right|
 \le2|X|+1\le21.
\]
In either case, $t=k-|K^{\circ}|\ge90-21=69$.
\end{proof}

\Needspace{10\baselineskip}
\begin{lemma}\label{lem:core-repaired}
For every $S\subseteq K^{\circ}\cup X$,
\[
 (t-2)\bigl(\widehat A[S]+2I\bigr)+2\boldsymbol{b}_S\boldsymbol{b}_S^{\T}\succeq0.
\]
Moreover, $W\subseteq K^{\circ}\cup X$ and
\[
 2\boldsymbol{b}_W^{\T}(\widehat A[W]+2I)^{-1}\boldsymbol{b}_W\le-(t-2).
\]
\end{lemma}

\begin{proof}
By Lemma~\ref{lem:minimal-core}, we have $t\ge69$.
For every $u\in K'$ and $v\in X$, we have
$uv\in E(G)$ if and only if $b_v=1$.
For any $S\subseteq K^{\circ}\cup X$, every vertex of $K'$ is
adjacent in $G$ to precisely the marked vertices of $S$.
In the vertex order $K',S$, we have
\[
 I-A(G[K'\cup S])=
 \begin{pmatrix}
  2I_t-J_t&-\one_t\boldsymbol{b}_S^{\T}\\
  -\boldsymbol{b}_S\one_t^{\T}&\widehat A[S]+2I-\boldsymbol{b}_S\boldsymbol{b}_S^{\T}
 \end{pmatrix}.
\]
We have
\[
 \one_t^{\T}(2I_t-J_t)^{-1}\one_t=-\frac{t}{t-2}.
\]
By Lemma~\ref{lem:interlacing} and $\lambda_2(G)\le1$,
\[
 n_-\bigl(I-A(G[K'\cup S])\bigr)\le1=n_-(2I_t-J_t).
\]
By Lemma~\ref{lem:schur-inertia}, the Schur complement of $2I_t-J_t$
is positive semidefinite, that is,
\[
 \widehat A[S]+2I+\frac{2}{t-2}\boldsymbol{b}_S\boldsymbol{b}_S^{\T}\succeq0.
\]
Multiplying by $t-2>0$ gives the first assertion.

Also, each row of
$\widehat A[K\cup X]+2I$ indexed by $K'$ has diagonal entry $2$
and all other entries zero. Deleting a vertex of $W\cap K'$ would leave a principal submatrix
that is not positive semidefinite, contrary to the minimality of
$(\overline G[W],\boldsymbol{b}_W)$. Thus $W\cap K'=\varnothing$, and hence
$W\subseteq K^{\circ}\cup X$.

Consider the matrix
\[
 M=\begin{pmatrix}
  \widehat A[W]+2I&\boldsymbol{b}_W\\
  \boldsymbol{b}_W^{\T}&1-\frac t2
 \end{pmatrix}.
\]
By Lemma~\ref{lem:minimal-indefinite}, $\widehat A[W]+2I$ is nonsingular
and $n_-(\widehat A[W]+2I)=1$. Applying Lemma~\ref{lem:schur-inertia} to
the Schur complements of $\widehat A[W]+2I$ and $1-\frac t2$ in $M$,
respectively, gives
\[
\begin{aligned}
 &n_-(\widehat A[W]+2I)
 +n_-\left(1-\frac t2-\boldsymbol{b}_W^{\T}(\widehat A[W]+2I)^{-1}\boldsymbol{b}_W\right)\\
 &\quad=n_-(M)
 =n_-\left(1-\frac t2\right)
 +n_-\left(\widehat A[W]+2I+\frac{2}{t-2}\boldsymbol{b}_W\boldsymbol{b}_W^{\T}\right).
\end{aligned}
\]
Since $1-\frac t2<0$ and the first assertion with $S=W$ gives
$\widehat A[W]+2I+\frac{2}{t-2}\boldsymbol{b}_W\boldsymbol{b}_W^{\T}\succeq0$,
we obtain
\[
 1-\frac t2-\boldsymbol{b}_W^{\T}(\widehat A[W]+2I)^{-1}\boldsymbol{b}_W\ge0.
\]
Thus $2\boldsymbol{b}_W^{\T}(\widehat A[W]+2I)^{-1}\boldsymbol{b}_W\le-(t-2)$.
\end{proof}

\begin{proof}[Proof of \cref{thm:main}]
Recall that we have assumed $\widehat A+2I\not\succeq0$.
Under this assumption, we fixed $X\subseteq U$ of minimum
cardinality with $T[X]\not\succeq0$, and then $W\subseteq K\cup X$
such that $(\overline G[W],\boldsymbol{b}_W)$ is isomorphic to a member of
$\mathcal D$. We also defined
$T_X$, $K^{\circ}$, $K'$, and $t$ from $X$.
By Lemmas~\ref{lem:minimal-core} and~\ref{lem:core-repaired}, we have
\[
 2\boldsymbol{b}_W^{\T}(\widehat A[W]+2I)^{-1}\boldsymbol{b}_W
 \le-(t-2)\le-67.
\]
By Proposition~\ref{prop:finite-screen}, we obtain
$\overline G[W]\cong H^*$ and $\boldsymbol{b}_W=\one_W$.
Since $K$ is an independent set in $\overline G$ and $\alpha(H^*)=3$,
we have $|W\cap K|\le3$. Consequently,
$|X|=|W|-|W\cap K|\ge10-3=7$.
In particular, \eqref{eq:Kv-bound} applies, and every vertex
of $X=W\cap U$ is marked.

We identify $\overline G[W]$ with $H^*$. Let $v_0$ be the universal vertex
(i.e., the vertex adjacent to every other vertex) of $H^*$. Order the
vertices of $W$ as $v_0$, followed by the vertices of the $K_6$,
$K_2$, and $K_1$ components of $H^*-v_0$. With this
ordering, the vector
\[
 \boldsymbol{z}=(43,-6,-6,-6,-6,-6,-6,-14,-14,-21)^{\T}
\]
satisfies $(2I+A(H^*))\boldsymbol{z}=\one$. Indeed, the coordinate equations
on the universal vertex and the three components are
\[
 2\cdot43-6\cdot6-2\cdot14-21=1,\qquad
 43-7\cdot6=43-3\cdot14=43-2\cdot21=1.
\]
Also, $\boldsymbol{z}^{\T}\one=43-6\cdot6-2\cdot14-21=-42$.
By Lemma~\ref{lem:core-repaired},
\[
 -84=2\one^{\T}(2I+A(H^*))^{-1}\one\le-(t-2).
\]
Thus $t\le86$, and hence $|K^{\circ}|=k-t\ge4$.

We can choose $u\in K^{\circ}$ nonadjacent to $v_0$ in $\overline G$.
Indeed, if $v_0\in X$, then $|K(v_0)|\le3$ by
\eqref{eq:Kv-bound}, so take $u\in K^{\circ}\setminus K(v_0)$.
If $v_0\in K^{\circ}$, take any $u\in K^{\circ}\setminus\{v_0\}$.
Since $v_0$ is universal in $H^*$, we have $u\notin W$.
Let $B=A(\overline G[W\cup\{u\}])$. In the vertex order
$W,\{u\}$, the matrix $B$ has the form
\[
 \begin{pmatrix}A(H^*)&\boldsymbol{w}\\\boldsymbol{w}^{\T}&0\end{pmatrix}.
\]
By the choice of $u$, $w_{v_0}=0$. Since $u\in K^{\circ}$,
there exists $v\in X$ with $u\in K(v)$. As $v$ is marked,
$uv\in E(\overline G)$, so $w_v=1$. Hence $\boldsymbol{z}^{\T}\boldsymbol{w}\le-6$.

Since $W\cup\{u\}\subseteq K^{\circ}\cup X$ and every vertex of
$W\cup\{u\}$ is marked, Lemma~\ref{lem:core-repaired} with
$S=W\cup\{u\}$ gives
 $(t-2)(B+2I)+2J_{|W|+1}\succeq0.$

Let $\boldsymbol{y}=(\boldsymbol{z}^{\T},1)^{\T}$. It follows that
$\boldsymbol{y}^{\T}\bigl((t-2)(B+2I)+2J_{|W|+1}\bigr)\boldsymbol{y}\ge0$.
However, since $t\ge69$,
\[
 \begin{aligned}
 &\boldsymbol{y}^{\T}\bigl((t-2)(B+2I)+2J_{|W|+1}\bigr)\boldsymbol{y}\\
 ={}&(t-2)\boldsymbol{y}^{\T}(B+2I)\boldsymbol{y}+2(-42+1)^2\\
 ={}&(t-2)\bigl(\boldsymbol{z}^{\T}(2I+A(H^*))\boldsymbol{z}+2\boldsymbol{z}^{\T}\boldsymbol{w}+2\bigr)
    +2(-42+1)^2\\
 \le{}&(-42-12+2)(t-2)+2\cdot41^2
 =3466-52t<0,
 \end{aligned}
\]
a contradiction. Therefore
$\widehat A(\overline G,\boldsymbol{b})+2I=\widehat A+2I\succeq0$.
By Lemma~\ref{lem:clique-forced}, we have $\boldsymbol{b}=\boldsymbol{b}_G$,
and hence $\widehat A(\overline G,\boldsymbol{b}_G)+2I\succeq0$.

Conversely, suppose that
$\widehat A(\overline G,\boldsymbol{b}_G)+2I\succeq0$.
Since $\boldsymbol{b}_G\boldsymbol{b}_G^{\T}$
has rank at most one, we have
\[
\lambda_2(\boldsymbol{b}_G\boldsymbol{b}_G^{\T}-I)=-1.
\]
By Lemma~\ref{lem:weyl},
\[
-1=\lambda_2(\boldsymbol{b}_G\boldsymbol{b}_G^{\T}-I)
\ge\lambda_{\min}(\widehat A(\overline G,\boldsymbol{b}_G))
  +\lambda_2(G)\ge-2+\lambda_2(G).
\]
Hence $\lambda_2(G)\le1$. This completes the proof of
Theorem~\ref{thm:main}.
\end{proof}

\section{Sharpness of the clique number bound}

In this section, we give a graph $G^*$ with clique number $89$ and
$\lambda_2(G^*)=1$ such that
$\widehat A(\overline{G^*},\boldsymbol{b}_{G^*})+2I\not\succeq0$.
Thus the clique number bound in Theorem~\ref{thm:main} is sharp.

Let \(K_{6,2,1}\) denote the complete tripartite graph with parts of
orders \(6,2,1\), and put
$G^*=K_{86}\gjoin\bigl(K_{6,2,1}\cup K_1\bigr)$.

\begin{theorem}\label{thm:lower}
The graph \(G^*\) satisfies \(|V(G^*)|=96\), \(\omega(G^*)=89\), and \(\lambda_2(G^*)=1\), but
$\widehat A(\overline{G^*},\boldsymbol{b}_{G^*})+2I\not\succeq0$.
\end{theorem}

\begin{proof}
The equitable partition with parts of orders $86,6,2,1,1$ has
quotient matrix
\[
 Q=\begin{pmatrix}
 85&6&2&1&1\\
 86&0&2&1&0\\
 86&6&0&1&0\\
 86&6&2&0&0\\
 86&0&0&0&0
 \end{pmatrix}.
\]
The vectors supported on $V(K_{86})$ whose coordinates sum to zero
give the eigenvalue $-1$ with multiplicity $85$. The analogous
subspaces on the independent parts of orders six and two give the
eigenvalue $0$ with total multiplicity six. The remaining eigenvalues
are those of $Q$, so the characteristic polynomial is
\[
 \begin{aligned}
 \chi_{G^*}(\lambda)
 &=\lambda^6(\lambda+1)^{85}\det(\lambda I-Q)\\
 &=\lambda^6(\lambda+1)^{85}(\lambda-1)
   (\lambda^4-84\lambda^3-964\lambda^2-2728\lambda-2064).
 \end{aligned}
\]
The quartic factor has exactly one positive root by Descartes' rule
of signs, and this root exceeds $1$ since the factor is negative
at $\lambda=1$. Hence $\lambda_2(G^*)=1$.
Moreover,
$\omega(G^*)=86+\omega\bigl(K_{6,2,1}\cup K_1\bigr)=86+3=89$.

Since every vertex of $G^*$ belongs to a clique of size $87$,
we have $\boldsymbol{b}_{G^*}=\one$. Recall that
$H^*=K_1\gjoin(K_6\cup K_2\cup K_1)$. Then
\[
 \widehat A(\overline{G^*},\boldsymbol{b}_{G^*})+2I
 =2I_{86}\oplus\bigl(2I+A(H^*)\bigr).
\]
However, by the calculation in the proof of
Proposition~\ref{prop:D-enumeration}, $\det\bigl(2I+A(H^*)\bigr)=-1$.
Therefore $\widehat A(\overline{G^*},\boldsymbol{b}_{G^*})+2I\not\succeq0$.
\end{proof}

\section{Structural characterization}

\begin{figure}[!htbp]
\captionsetup[subfigure]{font=small,skip=4pt,justification=centering}
\centering
\begin{subfigure}[b]{.27\linewidth}
\centering
\resizebox{!}{3.2cm}{%
\begin{tikzpicture}[thick]
\path[use as bounding box] (-0.8,-0.15) rectangle (2.8,3.15);

\node[circle, draw=black, fill=black, inner sep=2pt] (g2-a) at (1,0) {};
\node[circle, draw=black, fill=white, inner sep=2pt] (g2-b) at (1,3) {};
\node[circle, draw=black, fill=white, inner sep=2pt] (g2-c) at (1,2) {};
\node[circle, draw=black, fill=black, inner sep=2pt] (g2-g) at (0.5,1) {};
\node[circle, draw=black, fill=black, inner sep=2pt] (g2-h) at (1.5,1) {};

\draw (g2-a) -- (g2-g);
\draw (g2-a) -- (g2-h);
\draw (g2-c) -- (g2-g);
\draw (g2-c) -- (g2-h);
\draw (g2-b) -- (g2-c);

\end{tikzpicture}%
}
\caption{\strut$\mathbf H_1$}
\end{subfigure}\hspace{.02\linewidth}%
\begin{subfigure}[b]{.27\linewidth}
\centering
\resizebox{!}{3.2cm}{%
\begin{tikzpicture}[thick]
\path[use as bounding box] (-0.8,-0.15) rectangle (2.8,3.15);
\node[circle, draw=black, fill=black, inner sep=2pt] (g2-a') at (1,0.5) {};
\node[circle, draw=black, fill=white, inner sep=2pt] (g2-c') at (1,2) {};

\draw (g2-a') -- (g2-c');

\end{tikzpicture}%
}
\caption{\strut$\mathbf H_2$}
\end{subfigure}\hspace{.02\linewidth}%
\begin{subfigure}[b]{.27\linewidth}
\centering
\resizebox{!}{3.2cm}{%
\begin{tikzpicture}[thick]
\path[use as bounding box] (0.2,-0.15) rectangle (3.8,3.15);
\node[circle, draw=black, fill=black, inner sep=2pt] (g2-a1) at (1,0) {};
\node[circle, draw=black, fill=white, inner sep=2pt] (g2-b1) at (1,3) {};
\node[circle, draw=black, fill=white, inner sep=2pt] (g2-c1) at (1,2) {};
\node[circle, draw=black, fill=black, inner sep=2pt] (g2-g1) at (0.5,1) {};
\node[circle, draw=black, fill=black, inner sep=2pt] (g2-h1) at (1.5,1) {};

\draw (g2-a1) -- (g2-g1);
\draw (g2-a1) -- (g2-h1);
\draw (g2-c1) -- (g2-g1);
\draw (g2-c1) -- (g2-h1);
\draw (g2-b1) -- (g2-c1);

\node[circle, draw=black, fill=black, inner sep=2pt] (g2-a1') at (3,0.5) {};
\node[circle, draw=black, fill=white, inner sep=2pt] (g2-c1') at (3,2) {};

\draw (g2-a1') -- (g2-c1');

\draw (g2-a1') -- (g2-b1);
\draw (g2-a1') -- (g2-c1);

\draw (g2-c1') -- (g2-a1);
\draw (g2-c1') -- (g2-b1);
\draw (g2-c1') -- (g2-c1);
\draw (g2-c1') -- (g2-g1);
\draw (g2-c1') -- (g2-h1);

\end{tikzpicture}%
}
\caption{\strut$\mathbf H_1\widehat\cup\mathbf H_2$}
\end{subfigure}
\par\medskip
\caption{Marked union.}
\label{fig:marked-union}
\end{figure}
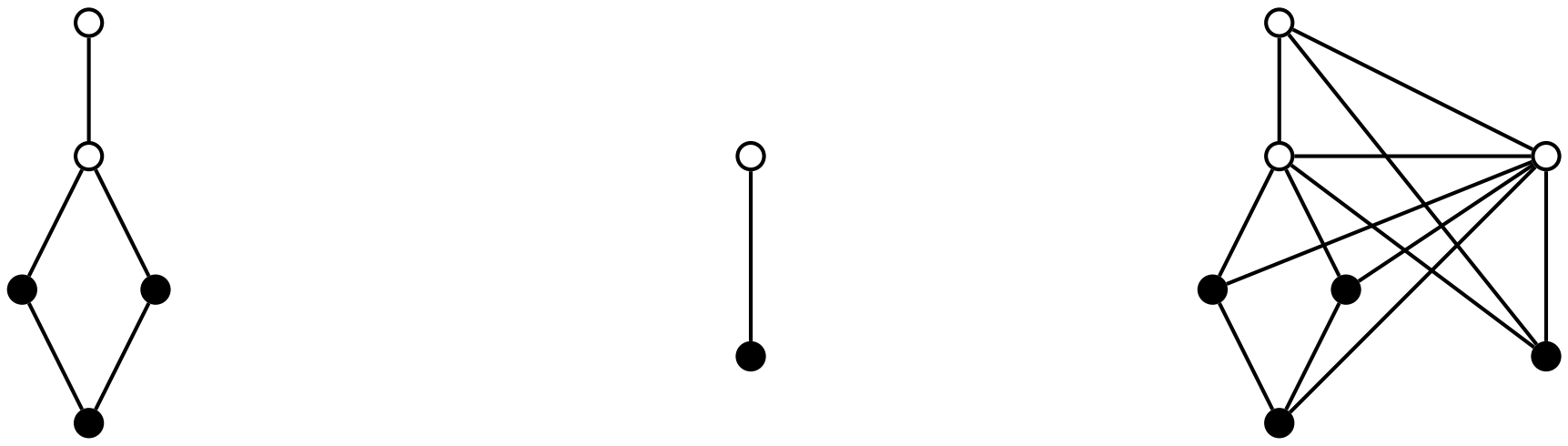

We recall the definitions and structural characterization from
\cite{ChenLiuShanStanicSubmitted}. The notation $2K_1$ denotes two isolated
vertices. For two vertex-disjoint marked graphs $\mathbf H_i=(H_i,\boldsymbol{b}_i)$
$(i=1,2)$, their \emph{marked union}
$\mathbf H_1\widehat\cup\mathbf H_2$ retains the
edges in $H_1$ and $H_2$ and joins vertices from different graphs
unless both are marked.  A marked graph is \emph{irreducible} if it
cannot be expressed as a marked union of two nonempty marked graphs.
Figure~\ref{fig:marked-union} illustrates the operation; black and
white vertices are marked and unmarked, respectively.
Panels (a) and (b) show $\mathbf H_1$ and $\mathbf H_2$,
and panel (c) shows their marked union.

\FloatBarrier

We next recall the graphs appearing in the characterization.
The \emph{line graph} $L(H)$ of a loopless multigraph $H$ has vertex
set $E(H)$, with two distinct vertices adjacent if their corresponding
edges have exactly one common endpoint in $H$.
A \emph{petal} is a pair of parallel edges joining a vertex to a new
vertex, and a \emph{blossom} consists of petals attached to the same
vertex.  For a simple graph $R$ on vertices $v_1,\ldots,v_s$ and
nonnegative integers $a_1,\ldots,a_s$, let
$H=R(a_1,\ldots,a_s)$ be the multigraph obtained by attaching
$a_i$ petals at $v_i$.  The graph $L(H)$ is called a
\emph{generalized line graph}.

\begin{figure}[htbp]
\captionsetup[subfigure]{font=small,skip=4pt,justification=centering}
\centering
\begin{subfigure}[b]{.28\linewidth}
\centering
\resizebox{!}{3.8cm}{%
\begin{tikzpicture}[scale=1.5]
\node[circle, draw=black, fill, inner sep=2pt, label=left:{$v_1$}] (v1') at (1,0) {};
\node[circle, draw=black, fill, inner sep=2pt, label=below:{$v_2$}] (v2') at (2,0) {};
\node[circle, draw=black, fill, inner sep=2pt, label=below:{$v_3$}] (v3') at (3,0) {};
\node[circle, draw=black, fill, inner sep=2pt, label={below:{$u_1^1$}}] (u1') at (1,-1) {};
\node[circle, draw=black, fill, inner sep=2pt, label=above:{$u_2^1$}] (u2') at (1.1,1.2) {};
\node[circle, draw=black, fill, inner sep=2pt, label=above:{$u_2^2$}] (u3') at (2.9,1.2) {};

\draw[thick] (v1') -- node[below,midway,yshift=2pt] {$e_{1}$} (v2') -- node[below,midway,yshift=2pt] {$e_{2}$} (v3');
\draw[thick] (v1') to [out=-60,in=60] node[right,midway,xshift=-2pt] {$f_{1,1}^{(2)}$} (u1');
\draw[thick] (v1') to [out=-120,in=120] node[left,midway,xshift=2pt] {$f_{1,1}^{(1)}$} (u1');

\draw[thick] (v2') to [out=100,in=-40] node[above,midway,yshift=2pt] {$f_{2,1}^{(2)}$} (u2');
\draw[thick] (v2') to [out=150,in=-100] node[left,midway] {$f_{2,1}^{(1)}$} (u2');

\draw[thick] (v2') to [out=80,in=-140] node[above,midway,yshift=3pt] {$f_{2,2}^{(1)}$} (u3');
\draw[thick] (v2') to [out=30,in=-80] node[right,midway,xshift=-2pt] {$f_{2,2}^{(2)}$} (u3');

\end{tikzpicture}%
}
\caption{\strut$H=P_3(1,2,0)$}
\end{subfigure}\hfill
\begin{subfigure}[b]{.36\linewidth}
\centering
\resizebox{!}{3.8cm}{%
\begin{tikzpicture}[scale=1.5]
\node[circle, draw=black, fill, inner sep=2pt, label=left:$e_{1}$] (a') at (0,0) {};
\node[circle, draw=black, fill, inner sep=2pt, label=left:$f_{1,1}^{(1)}$] (c') at (-0.75,-0.75) {};
\node[circle, draw=black, fill, inner sep=2pt, label=right:$f_{1,1}^{(2)}$] (d') at (0.75,-0.75) {};

\node[circle, draw=black, fill, inner sep=2pt, label=left:$f_{2,1}^{(1)}$] (e') at (-0.75,0.75) {};
\node[circle, draw=black, fill, inner sep=2pt, label=right:$f_{2,2}^{(2)}$] (h') at (2.25,0.75) {};
\node[circle, draw=black, fill, inner sep=2pt, label=left:$f_{2,1}^{(2)}$] (f') at (0,1.5) {};
\node[circle, draw=black, fill, inner sep=2pt, label=right:$f_{2,2}^{(1)}$] (g') at (1.5,1.5) {};
\node[circle, draw=black, fill, inner sep=2pt, label=right:$e_{2}$] (b') at (1.5,0) {};

\draw[thick] (a') -- (b');
\draw[thick] (a') -- (c');
\draw[thick] (a') -- (d');
\draw[thick] (a') -- (e');
\draw[thick] (a') -- (f');
\draw[thick] (a') -- (g');
\draw[thick] (a') -- (h');

\draw[thick] (b') -- (e');
\draw[thick] (b') -- (f');
\draw[thick] (b') -- (g');
\draw[thick] (b') -- (h');

\draw[thick] (e') -- (g');
\draw[thick] (e') -- (h');

\draw[thick] (f') -- (g');
\draw[thick] (f') -- (h');

\end{tikzpicture}%
}
\caption{\strut$L(H)$}
\end{subfigure}\hfill
\begin{subfigure}[b]{.32\linewidth}
\centering
\resizebox{!}{3.8cm}{%
\begin{tikzpicture}[scale=1.5]
\node[circle, draw=black, fill, inner sep=2pt, label={[yshift=3pt]left:$e_{1}$}] (a'') at (0,0) {};
\node[circle, draw=black, fill, inner sep=2pt, label={[label distance=-2pt]below right:$e_{2}$}] (b'') at (1.5,0) {};
\node[circle, draw=black, fill, inner sep=2pt, label=left:$f_{1,1}^{(1)}$] (c'') at (-0.75,-1) {};
\node[circle, draw=black, fill, inner sep=2pt, label=left:$f_{1,1}^{(2)}$] (d'') at (0.75,-1) {};

\node[circle, draw=black, fill, inner sep=2pt, label=left:$f_{2,1}^{(1)}$] (e'') at (-0.75,0.75) {};
\node[circle, draw=black, fill, inner sep=2pt, label=right:$f_{2,2}^{(2)}$] (h'') at (2.25,0.75) {};
\node[circle, draw=black, fill, inner sep=2pt, label=left:$f_{2,1}^{(2)}$] (f'') at (0,1.5) {};
\node[circle, draw=black, fill, inner sep=2pt, label=right:$f_{2,2}^{(1)}$] (g'') at (1.5,1.5) {};

\node[circle, draw=black, fill=white, inner sep=2pt, label=below:$v_2$] (l1'') at (0.75,-1.5) {};
\node[circle, draw=black, fill=white, inner sep=2pt, label=left:$v_1$] (l2'') at (-0.75,-0.5) {};
\node[circle, draw=black, fill=white, inner sep=2pt, label=right:$v_3$] (l3'') at (2.25,-0.5) {};

\draw[thick] (a'') -- (b'');
\draw[thick] (a'') -- (c'');
\draw[thick] (a'') -- (d'');
\draw[thick] (a'') -- (e'');
\draw[thick] (a'') -- (f'');
\draw[thick] (a'') -- (g'');
\draw[thick] (a'') -- (h'');

\draw[thick] (b'') -- (e'');
\draw[thick] (b'') -- (f'');
\draw[thick] (b'') -- (g'');
\draw[thick] (b'') -- (h'');

\draw[thick] (e'') -- (g'');
\draw[thick] (e'') -- (h'');

\draw[thick] (f'') -- (g'');
\draw[thick] (f'') -- (h'');

\draw[thick, densely dashed] (l1'') -- (c'');
\draw[thick, densely dashed] (l1'') -- (d'');

\draw[thick, densely dashed] (l2'') -- (b'');
\draw[thick, densely dashed] (l2'') -- (e'');
\draw[thick, densely dashed] (l2'') -- (f'');
\draw[thick, densely dashed] (l2'') -- (g'');
\draw[thick, densely dashed] (l2'') -- (h'');

\draw[thick, densely dashed] (l3'') -- (a'');
\draw[thick, densely dashed] (l3'') -- (c'');
\draw[thick, densely dashed] (l3'') -- (d'');
\draw[thick, densely dashed] (l3'') -- (e'');
\draw[thick, densely dashed] (l3'') -- (f'');
\draw[thick, densely dashed] (l3'') -- (g'');
\draw[thick, densely dashed] (l3'') -- (h'');

\draw[thick, densely dashed] (l1'') -- (l2'');
\draw[thick, densely dashed] (l2'') -- (l3'');
\draw[thick, densely dashed] (l1'') -- (l3'');

\end{tikzpicture}%
}
\caption{\strut$\mathbf L^*(H)$}
\end{subfigure}
\par\medskip
\caption{The construction of $\mathbf L^*(H)$.}
\label{fig:extended-glg}
\end{figure}
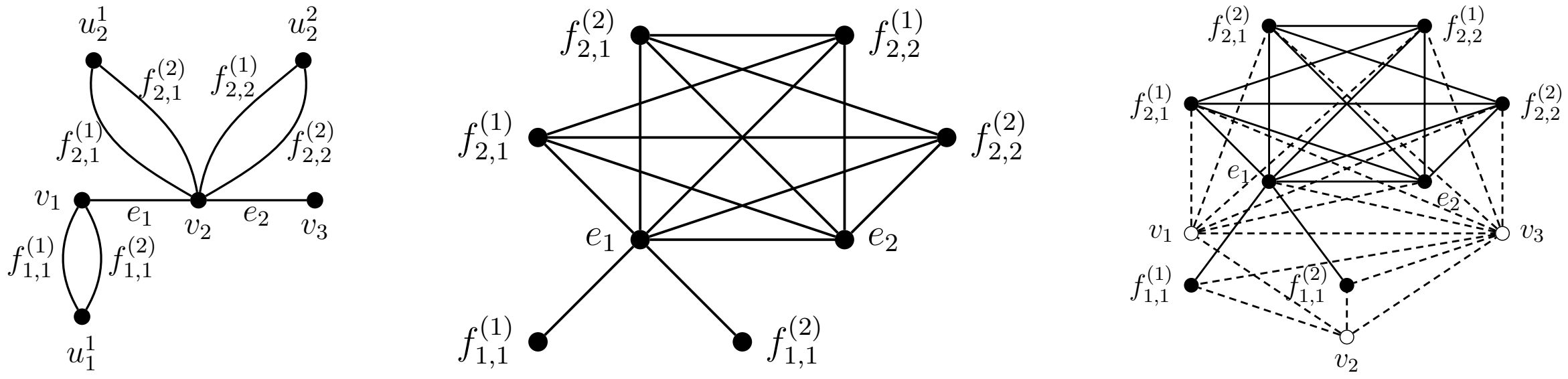

The graph $L^*(H)$ is obtained from the disjoint union of $L(H)$ and
an additional complete graph on $v_1,\ldots,v_s$ by joining a vertex
$e\in V(L(H))=E(H)$ to $v_i$ exactly when $e$ is not incident with
$v_i$ in $H$.  Marking all vertices of $L(H)$ and leaving the additional
complete graph unmarked gives the \emph{extended generalized line graph},
denoted by $\mathbf L^*(H)$.
Figure~\ref{fig:extended-glg} shows this construction for
$H=P_3(1,2,0)$, where $P_3$ is the path on three vertices.
In the figure, $e_1,e_2$ are the edges of $P_3$, and
$u_i^j,f_{i,j}^{(1)},f_{i,j}^{(2)}$ denote the new vertex and two
parallel edges of the $j$-th petal at $v_i$.
Panels (a)--(c) show $H$, $L(H)$, and $\mathbf L^*(H)$,
respectively, from left to right. In panel (c), dashed edges indicate
the adjacencies added to $L(H)$.

A connected graph $H$ with $\lambda_{\min}(A(H))\ge-2$ that is not a
generalized line graph is called an \emph{exceptional graph}.

\Needspace{10\baselineskip}
\begin{theorem}[{\cite[Theorem~2.5]{ChenLiuShanStanicSubmitted}}]\label{thm:marked-structure}
A marked graph $(H,\boldsymbol{b})$ satisfies
$\lambda_{\min}(\widehat A(H,\boldsymbol{b}))\ge-2$ if and only if it is a
marked union of irreducible marked graphs, each of which is one of
the following:
\begin{enumerate}
\item[(i)] an induced marked subgraph of an extended generalized line graph;
\item[(ii)] $(2K_1,\boldsymbol0)$;
\item[(iii)] an exceptional graph with all vertices marked.
\end{enumerate}
\end{theorem}

\begin{proof}[Proof of \cref{thm:large-clique-structure}]
For $\omega(G)\ge90$, Theorem~\ref{thm:main} gives
$\lambda_2(G)\le1$ if and only if
$\widehat A(\overline G,\boldsymbol{b}_G)+2I\succeq0$.
The assertion follows from Theorem~\ref{thm:marked-structure}.
\end{proof}

\section*{Data availability}\label{sec:data-availability}
The code and data supporting the computations in
Propositions~\ref{prop:D-enumeration} and~\ref{prop:finite-screen},
including the Jupyter notebook (\texttt{L2C90.ipynb}),
the catalogue of minimal forbidden marked graphs (\texttt{D.txt}),
and instructions for reproducing the computations,
are publicly available on GitHub and Zenodo:
\par\noindent
GitHub: \url{https://github.com/Chaohui-Chen/lambda2-clique90-verification}
\par\noindent
Zenodo: \url{https://zenodo.org/records/24913338}


\section*{Declaration of Generative AI Use}
During the preparation of this manuscript, the authors used ChatGPT
(OpenAI) to assist with the revision and presentation of the manuscript.
After using this tool, the authors reviewed and edited the content as
needed and take full responsibility for the content of the publication.

\end{document}